\documentclass[a4paper]{article}

\newif\ifdraft
\draftfalse

\usepackage[utf8]{inputenc}
\usepackage[english]{babel}
\usepackage{amsmath, amsthm, amssymb}
\usepackage{mathrsfs}
\usepackage[numbers]{natbib}
\usepackage{color}
\usepackage{hyperref}

\theoremstyle{plain}

\newtheorem{theorem}{Theorem}
\newtheorem{lemma}[theorem]{Lemma}

\newtheorem*{lemma*}{Lemma}
\newtheorem{corollary}[theorem]{Corollary}

\newtheorem{proposition}[theorem]{Proposition}

\theoremstyle{definition}
\newtheorem{definition}[theorem]{Definition}

\newtheorem{remark}[theorem]{Remark}

\newcommand{\cH}{\mathscr H}
\newcommand{\E}{{\mathbb E}}
\newcommand{\N}{{\mathbb N}}
\newcommand{\R}{{\mathbb R}}
\renewcommand{\P}{{\mathbb P}}
\newcommand{\Q}{{\mathbb Q}}

\definecolor{darkgreen}{rgb}{0., 0.6, 0.}

\newenvironment{detail}{%
  \ifdraft
    \par\noindent\color{darkgreen}\scriptsize{}***Detail:%
  \else
    \setbox0=\vbox\bgroup
  \fi
}{%
  \ifdraft
    ***\par
  \else
    \egroup
  \fi
}

\title{Avoiding the one-dimensional Brownian graph with nearly constant functions}

\author{Gunther Leobacher  and Alexander Steinicke}

\begin{document}

\maketitle

\begin{abstract}
We show that for any fixed $a\in\mathbb R$ and $\delta>0$, almost every Brownian path, with respect to Wiener measure, admits a pure-jump function $\gamma$, possibly depending on the path, with finitely many jumps, $\|\gamma-a\|_\infty+V_0^1(\gamma)<\delta$, and a graph disjoint from the Brownian graph.
We extend the result to continuous semimartingales.
\end{abstract}

\bigskip

\noindent Keywords: Brownian motion; sample-path level sets;
 permeable graphs; continuous semimartingales

\noindent MSC 2020: 60J65, %Brownian motion
60G17 %Sample path properties of stochastic processes

\section{Introduction}

It is a well-established fact, see, e.g., \cite[Theorem 2.28]{peres2010}, that the zero set of a path of a standard Brownian motion is a non-empty perfect set (and therefore uncountable) almost surely. Formulated another way: Let $a\in \R$.  With probability 1, a standard Brownian path on the index set $[0,1]$  
either has the level set $\{t\in[0,1]\colon B(t)=a\}$ uncountable or empty.  

If we replace the constant function with value \(a\) by a process \(\gamma\) that is allowed to have jumps and may depend on the Brownian path,
it is obvious that \(\gamma\) can be chosen to avoid the Brownian path completely and, at the same time, stay close to the level $a$. (For example, for any given 
$\delta>0$ set $\gamma(t)=a1_{B(t)\ne a}+(a+\delta)1_{B(t)= a}$.) 
However, it is not so clear if \(\gamma\) can have arbitrarily small variation at the same time, 
thus being close to a constant function in that sense, too. Further, it is obvious that a continuous process starting in 0 and having small variation 
must intersect the Brownian path in more than one point with positive probability. But do those intersection points have to be uncountably many, as for the constant function?  

The first question is answered by our main result:

\begin{theorem}\label{th:bm-permeable}
Let $\big(B(t)\big)_{t\in [0,1]}$ be a standard Brownian motion, \(a\in \R\) and \(\delta>0\).
Then there exists a  pure jump process $\big(\gamma(t)\big)_{t\in [0,1]}$ with 
\begin{enumerate}
\item \(\gamma\) has at most finitely many jumps;
\item \(|\gamma(0)-a|+V_0^1(\gamma)<\delta\);
\item \(\{t\in [0,1]\colon B(t)=\gamma(t)\}=\emptyset\);
\end{enumerate}  
almost surely.
\end{theorem}

Note that \(|\gamma(0)-a|+V_0^1(\gamma)<\delta\) can be replaced by $\|\gamma-a\|_{\infty}+V_0^1(\gamma)<\delta$ to give an equivalent statement.
  
The second question about the intersections with a continuous function of small variation is subsequently answered in the negative by the immediate Corollary \ref{thm:cor-continuous}.

A further consequence of the main theorem is that the same conclusion holds true if the standard Brownian motion is replaced by
a general continuous semimartingale.

\medskip

We report earlier results concerning intersections of Brownian paths with other functions, in particular the zero function.
We already recalled that the set of zeros of a Brownian path is uncountable almost surely.
Taylor \cite{Taylor_1955} shows that the $\frac{1}{2}$-Hausdorff-measure of the zero set of
a Brownian path is 0 almost surely. The exact Hausdorff-Besicovitch gauge function has been computed 
by Taylor and Wendel \cite{TaylorWendel1966}.
\cite[Proposition 1.1]{AntRus11} establishes that if $f$ is $\frac{1}{2}$-Hölder-continuous, then 
the zero set of a Brownian path minus $f$ has no isolated points almost surely in $(0,\infty)$. On the other hand, 
\cite[Theorem 1.2]{AntRus11} says that for every $\alpha<\frac{1}{2}$ one can find a deterministic $\alpha$-Hölder 
continuous function $f$ such that a Brownian path minus $f$ has isolated zeros in $(0,\infty)$ with positive probability.
Their work thus provides partial answers to \cite[Selected open problems (1)(b)]{peres2010}.
All of the above consider intersections of Brownian paths with (deterministic)
functions. In contrast, we consider the intersection of Brownian paths with processes, which gives more flexibility for avoiding 
them.  
See also \cite{AngBal18} for related results. 

Our result Theorem \ref{th:bm-permeable} also relates to the concept of functions with permeable graphs, cf.~\cite{BuLeSt22}. 
Theorem 3 there
states that the functions with permeable graphs contain a dense $G_\delta$-set, and are therefore
the `typical functions'. 
Following the definition of a function with permeable graph, our main result Theorem \ref{th:bm-permeable}  can be summarized as
stating that almost all (w.r.t.~the Wiener measure) continuous functions have a permeable graph. 
Therefore, the continuous functions with permeable graph constitute a co-meager subset of $C([0,1])$ 
having full measure.
On the other hand, in \cite{BuLeSt22} also an example of a continuous function (Hölder-continuous with exponent $\approx 0.42$) with impermeable 
graph is constructed.

\medskip

\subsection{Strategies that do not work}

Before showing the main theorem in Section \ref{sec:main}, we briefly describe strategies to construct 
a function of finite variation from the assertion of Theorem \ref{th:bm-permeable} that provide some insight
into the problem, but fell short of leading to a viable proof of (im-)permeability of Brownian paths.   
\smallskip

\textbf{No adapted processes.}
From our proof of Theorem \ref{th:bm-permeable} it is reasonable to conjecture that
adapted processes are not appropriate candidates for the function $\gamma$, as 
our construction uses information from the whole path.  

This is also supported by the following example: Let $X=[W,Y]$ (quadratic covariation) for some 
process $Y$ for which the stochastic exponential is a martingale. Then the set $\{X=W\}$ is the same as $\{W-[W,Y]=0\}$, and by Girsanov's theorem, 
there is an equivalent measure under which $W-[W,Y]$ is a Brownian motion, thus has uncountably many intersections for all levels between its extrema.

\smallskip

\textbf{Jumping with the modulus of continuity.}
Consider functions $f$ for which there is a dense set sets of
numbers $y$ such that the $y$-level set has a Hausdorff-Besicovitch dimension gauge function $\varphi$ which is larger than its modulus of continuity $\psi $ on intervals shorter than a certain threshold length. Then one can use the following avoiding strategy: Keep the function zero except on a union of intervals $I_1\cup\dotsb\cup I_n$, that cover the level set close to a zero value such that, for a given $\varepsilon>0$, $\sum_{k=1}^n\psi(I_k)<\varepsilon$. On each of those intervals, we set our strategy to follow the modulus of continuity from the right and left boundary, and keep it zero otherwise. The resulting variation will be bounded by $2\sum_{k=1}^n\psi(I_k)<2\varepsilon$, and hence becomes arbitrarily small. Such a strategy can be employed for fractional Brownian motion paths with Hurst index $H>\frac{1}{2}$ since their level sets are a.s.~of Hausdorff-dimension $1-H<\frac{1}{2}$, and the function $\varphi^H(x):=x^{1-H}$ is larger than their modulus of continuity $\psi(x):=x^H$, see \cite{companion_paper}. However, the same does not work for Brownian motion, where $\varphi(x)=c\sqrt{2x\log\log(1/x)}$ for some constant $c$, but the modulus of continuity is $\psi(x)=\sqrt{2x\log(1/x)}$ which is slightly larger (see e.g.~\cite[Sections 1.2 and 6.4]{peres2010}). The strategy in Section \ref{sec:main} will follow a similar principle, but jump by the size of the maximum on small intervals instead of following the modulus of continuity.

\smallskip

\textbf{Naive jumping over small excursions.}
One might conceive a pure jump path that avoids Brownian motion as follows: start in $\frac 1 n$ at 0, pass over small (and many) 
Brownian excursions, i.e., ones that do not exceed $\frac 1 n$, and jump to 0 at the start of a large excursion, back to $\frac 1 n$ at its end. Continue in this fashion
until the end of the interval $[0,1]$. 
Denote by $A_n$ the set of continuous functions on $[0,1]$ that start and end in 0 and are positive or negative in between, and have a supremum norm larger than $\frac{1}{n}$. Further let $N([0,1],A_n)$ be the number of excursions of our Brownian motion that lie in $A_n$ after rescaling.
The variation of an avoiding function as described above is then $\frac{2(1+\eta)}{n}N([0,1],A_n)$, where $\eta>0$ is a positive number (to avoid the small excursions without touching them).  By It\^o's Theorem on excursions, see e.g.~\cite[Chapter XII, Theorem 2.4]{revuz2004continuous} or \cite[Ch.~IV, 3.]{borodin2002}, we know that $N$ is a Poisson random measure. The expectation $\E(N([0,1],A_n))$ equals the intensity measure $\nu(A_n)=n$, by a result of D.~Williams (see \cite[p.~98]{Williams79}, \cite[Ch.~IV, 3.16.]{borodin2002},  \cite[Chapter XII, Theorem 2.4]{revuz2004continuous} or \cite[Ch.~VI.~(51.2) Proposition]{RW1}). Setting $A_0:=\emptyset$, we have 
\begin{align*}
\frac{2(1+\eta)}{n}N([0,1],A_n)=\frac{2(1+\eta)}{n}\sum_{k=1}^{n}N([0,1],A_{k}\setminus A_{k-1}),
\end{align*}
which is a sum of i.i.d.~random variables of expectation $\nu(A_k\setminus A_{k-1})=k-(k-1)=1$. Therefore, by the strong law of large numbers, we get a.s.~for our variation
\begin{align*}
\frac{2(1+\eta)}{n}N([0,1],A_n)\to 2(1+\eta),
\end{align*} 
a constant value. Hence, this avoiding strategy is still too coarse.

\smallskip

 In the next section we will build our successful strategy on a similar idea, jumping over excursion maxima (resp.~minima) and keeping the function zero otherwise, but with refined analysis of appropriate excursions.
In Section \ref{sec:corollaries} we conclude by formulating corollaries, such as the answer to our second main question, and by generalizing the main result to continuous local martingales.

\section{Proof of the main theorem}\label{sec:main}

\begin{definition}[Brownian local time]
Let $\big(B(t)\big)_{t \geq 0}$ be a Brownian motion.
The local time of $B$ at level $a \in \R$ is the unique (up to evanescence) process $\big(L^a(t)\big)_{t \geq 0}$
which is non-decreasing and continuous in $t$ and adapted to the natural filtration of $B$,
and which satisfies the occupation time formula
\[
\int_0^t f(B(s))\,ds = \int_{\R} f(a)\,L^a(t)\,da
\]
for all $t \geq 0$ and all bounded Borel functions $f \colon \R \to \R$.
In particular, we write $L(t) := L^0(t)$ for the local time of $B$ at $0$.
See, e.g., \cite[Ch.\ VI \S 2]{revuz2004continuous}, or \cite[Ch.\ Sec.\ 3.6 A]{karatzas-shreve}, \cite[Ch.\ 6, Sec.\ 6.1]{peres2010}, \cite[Definition (10)]{takacs1995}.
\end{definition}

\begin{lemma}\label{lem:supp}
Almost surely, for all $0\le s<t\le 1$,
\[
\mathrm{Zero}\cap(s,t)\neq\emptyset\iff L(t)>L(s).
\]
Moreover, since $\P(B(1)=0)=0$, almost surely $\mathrm{Zero}\cap(s,1]\ne\emptyset\iff L(1)>L(s)$ for all $s\in[0,1)$.
\end{lemma}

\begin{proof}
See, e.g.\ \cite[Ch.~VI]{revuz2004continuous} or \cite[Ch.~6]{peres2010}.
\end{proof}

\begin{proposition}\label{prop:null}
Almost surely, $\cH^{1/2}(\mathrm{Zero}\cap[0,1])=0$,
where $\cH^{1/2}$ denotes the $\frac{1}{2}$-Hausdorff-measure on $\R$.
\end{proposition}

\begin{proof}
This is a classical result from \cite[Theorem 5]{Taylor_1955}. See also \cite[Exercise 4.14]{peres2010}.
\end{proof}

\begin{proposition}\label{prop:cover}
For every $n\in\N$ there are a $\mathcal G$-measurable random variable $J_n$ with values in $\N$ and, for $j\in\N$, $\mathcal G$-measurable random variables $\alpha_j^{(n)},\beta_j^{(n)}$ such that, almost surely,
\begin{enumerate}
\item $0\le\alpha_j^{(n)}<\beta_j^{(n)}\le1$ for $j=1,\dots,J_n$;
\item $\mathrm{Zero}\cap[0,1]\subseteq\bigcup_{j=1}^{J_n}[\alpha_j^{(n)},\beta_j^{(n)}]$;
\item $\sum_{j=1}^{J_n}\big(\beta_j^{(n)}-\alpha_j^{(n)}\big)^{1/2}<2^{-n}$.
\end{enumerate}
\end{proposition}

\begin{proof}
We split the proof into several steps.

\emph{Step 1:} We define a countable list of candidate covers.
Let $F_1,F_2,\dots$ be an enumeration of all nonempty finite families of open intervals $(a,b)$ with $a<b$ rational and $(a,b)\cap[0,1]\ne\emptyset$. For a family $F$ put
\[
\operatorname{cont}(F):=\sum_{(a,b)\in F}(b-a)^{1/2},\qquad C(F):=[0,1]\setminus\bigcup_{(a,b)\in F}(a,b),
\]
so $C(F)$ is compact. Call $i$ \emph{admissible for $n$} if $\operatorname{cont}(F_i)<2^{-n}$; this is a deterministic condition. Let
\[
G_i:=\{K\cap C(F_i)=\emptyset\}=\Big\{K\subseteq\bigcup_{(a,b)\in F_i}(a,b)\Big\}.
\]

\emph{Step 2:} We show that $G_i\in\mathcal G$. 
Let \[\mathcal{R}:=\{(s,t)\colon s,t\in [0,1]\cap \Q,\ s<t \}\cup\{(s,1]\colon s\in [0,1)\cap \Q\}.\]
For $I=(s,t)\in \mathcal{R}$ put $\mu(I):=L(t)-L(s)$, resp.\ $L(1)-L(s)$. The elements of $\mathcal{R}$ are relatively open in $[0,1]$, and there are countably many finite families of them.  Let $\Omega_0$ be the almost sure event of Lemma~\ref{lem:supp}. We claim that on $\Omega_0$
for every compact $C\subseteq[0,1]$,
\begin{equation}\label{eq:Gi}
K\cap C=\emptyset\iff\exists I_1,\dots,I_r\in \mathcal{R}\colon\ C\subseteq\bigcup_{k=1}^r I_k,\ \ \mu(I_1)=\dots=\mu(I_r)=0.
\end{equation} Since for fixed $C=C(F_i)$ the condition ``$C\subseteq\bigcup_k I_k$'' is deterministic, \eqref{eq:Gi} writes $G_i$, up to a null set, as a countable union of finite intersections of events $\{\mu(I)=0\}\in\sigma(L(t)\colon t\in[0,1])$, so $G_i\in\mathcal G$.

Proof of \eqref{eq:Gi}. ``$\Leftarrow$'': on $\Omega_0$, $\mu(I_k)=0$ implies $K\cap I_k=\emptyset$ by Lemma~\ref{lem:supp}, hence $K\cap C=\emptyset$. ``$\Rightarrow$'': if $K\cap C=\emptyset$ then $0\notin C$ (as $0\in K$), and since $K,C$ are disjoint compact sets, $d:=\operatorname{dist}(K,C)>0$. Every $c\in C$ lies in some interval $I\in \mathcal{R}$ with $I\subseteq(c-d,c+d)\cap(0,1]$ (take $(s,t)$ with rational $s<c<t$ close to $c$ if $c<1$, and $(s,1]$ if $c=1$). Such an $I$ is disjoint from $K$, so $\mu(I)=0$ by Lemma~\ref{lem:supp}. By compactness, finitely many of these intervals cover $C$.

\emph{Step 3:} We show that, almost surely, a covering family $F_i$ with admissible $i$ exists.
Let $\Omega_1$ be the almost sure event of Proposition~\ref{prop:null}, and fix $\omega\in\Omega_1$. Since $\cH^{1/2}(K)=0$, 
there are sets $U_1,U_2,\dots$ covering $K$ with $\sum_j(\operatorname{diam}U_j)^{1/2}<2^{-n-1}$. Each $U_j$ lies in a closed interval $[u_j,v_j]$ of length $\operatorname{diam}U_j$. Choose rationals $a_j<u_j$ and $b_j>v_j$ with $b_j-a_j\le\operatorname{diam}U_j+4^{-(n+2+j)}$. Since $\sqrt{x+y}\le\sqrt x+\sqrt y$,
\[
\sum_j(b_j-a_j)^{1/2}\le\sum_j(\operatorname{diam}U_j)^{1/2}+\sum_j2^{-(n+2+j)}<2^{-n-1}+2^{-n-2}<2^{-n}.
\]
The open intervals $(a_j,b_j)$ cover the compact set $K$, so finitely many of them do; discarding those not meeting $[0,1]$, we obtain a family that equals $F_i$ for some $i$ admissible for $n$ with $\omega\in G_i$.

\emph{Step 4:} 
Define $N_n(\omega):=\min\{i\colon i\text{ admissible for }n,\ \omega\in G_i\}$, with $\min\emptyset:=\infty$. Then
\[
\{N_n=i\}=G_i\cap\bigcap_{\substack{i'<i\\ i'\text{ admissible}}}G_{i'}^{\,c}\in\mathcal G\quad(i\text{ admissible}),
\]
and $\P(N_n<\infty)=1$ by Step~3. On $\{N_n=i\}$ let $J_n$ be the number of intervals in $F_i$, list them as $(a_1,b_1),\dots,(a_{J_n},b_{J_n})$ in a fixed (say lexicographic) order, and put
\[
\alpha_j^{(n)}:=\max(a_j,0),\qquad\beta_j^{(n)}:=\min(b_j,1),\qquad j=1,\dots,J_n .
\]
For definiteness, set $J_n:=1$ and $\alpha_1^{(n)}:=0$, $\beta_1^{(n)}:=1$ on $\{N_n=\infty\}$ (which is a $\P$-null set). 

On $\{N_n<\infty\}$, we have: (1): since $a_j<b_j$ and $(a_j,b_j)\cap[0,1]\ne\emptyset$, we have $b_j>0$ and $a_j<1$, so $0\le\alpha_j^{(n)}<\beta_j^{(n)}\le1$. (2): $K\subseteq[0,1]\cap\bigcup_j(a_j,b_j)\subseteq\bigcup_j[\alpha_j^{(n)},\beta_j^{(n)}]$. (3): $\beta_j^{(n)}-\alpha_j^{(n)}\le b_j-a_j$, so the sum is at most $\operatorname{cont}(F_i)<2^{-n}$.
\end{proof}

\begin{remark}
Proposition~\ref{prop:cover} only uses that $\cH^{1/2}(K)=0$ almost surely and that $K$ is determined by $L$ via Lemma~\ref{lem:supp}; it does not depend on how Proposition~\ref{prop:null} is proved. For a Brownian motion started at $x\ne0$, both propositions follow from the case $x=0$ by the strong Markov property at the first hitting time $T_0$ of $0$: then $\mathrm{Zero}=T_0+\mathrm{Zero}_W$ for the Brownian motion $W(u):=B(T_0+u)$, $\cH^{1/2}$ is translation invariant, and $T_0=\inf\{t\colon L(t)>0\}$ almost surely.
\end{remark}

\begin{definition}
Let $\big(B(t)\big)_{t\in [0,\infty)}$ be a standard Brownian motion. Let 
\(\tau_1:=\sup\{t\in[0,1]\colon B(t)=0\}\) and \(\tau_2:=\inf\{t\ge 1\colon B(t)=0\}\).

The stochastic process with index set $[0,1]$ defined by
\[
t\mapsto (\tau_2-\tau_1)^{-\frac 1 2}B((\tau_2-\tau_1)t+\tau_1)
\]
is called a {\em signed standard Brownian excursion}.
\end{definition}

The statement of the following proposition is a consequence of \cite[Section 4]{chung1976}.
See also \cite{DurrIgle77,DurrIgleMill77}.

\begin{proposition}\label{prop:pi-quadrat-sechstel}
Let $X$ be a signed standard Brownian excursion. Then 
\[
\E\Big(\sup_{t\in [0,1]}X(t)^2\Big)=\frac{\pi^2}{6}\,.
\]
\end{proposition}
\begin{proof}
By symmetry, $M:= \sup_{t\in [0,1]}|X(t)|$ has the same distribution as the supremum of a nonnegative standard Brownian excursion. Its distribution tail function is given by 
$$\P(M>x)=2\sum_{k=1}^\infty e^{-\frac{(2kx)^2}{2}}((2kx)^2-1),$$
see \cite[Theorem 6.2]{DurrIgleMill77} or \cite[(3.2) Corollary]{DurrIgle77}. For the second moment we obtain
\begin{align*}
&\E \big(M^2 \big)=\int_{0}^\infty\P(M^2>x)dx=\int_{0}^\infty\P(M>\sqrt{x})dx\\
&=\int_{0}^\infty \bigg(2\sum_{k=1}^\infty e^{-\frac{(2k)^2x}{2}}((2k)^2x-1)\bigg) dx\\
&=2\sum_{k=1}^\infty \int_{0}^\infty e^{-\frac{(2k)^2x}{2}}((2k)^2x-1) dx
=2\sum_{k=1}^\infty\frac{1}{2k^2}=\frac{\pi^2}{6}\,,
\end{align*}
since $\int e^{-\frac{(2k)^2x}{2}}((2k)^2x-1) dx = e^{-\frac{(2k)^2x}{2}}(-\frac{1}{2k^2}-2x)  +\mathrm{const}$, where 
interchanging sum and integral is allowed since $(x,k)\mapsto e^{-\frac{(2k)^2x}{2}}((2k)^2x+1)$ is a positive, absolutely integrable
function dominating $(x,k)\mapsto e^{-\frac{(2k)^2x}{2}}((2k)^2x-1)$.
This proves the assertion.
\end{proof}

\begin{lemma}\label{th:max-exc}
Let $B$ be a standard Brownian motion. 

Let \(\mathcal G:= \sigma(L(t)\colon t\in [0,1])\vee \mathcal N\), where $\mathcal N$ are the $\P$-null sets.
Let $\tau_1,\tau_2$ be $\mathcal G$ measurable, $[0,1]$-valued random variables with $\tau_1<\tau_2$ a.s.\ and $B(\tau_1)=B(\tau_2)=0$.

Then 
\[
\E\Big(\sup_{[\tau_1,\tau_2]}\big|B(t)\big|\Big|\mathcal G\Big)\le \frac{\pi}{\sqrt{6}}(\tau_2-\tau_1)^\frac{1}{2}.
\]
\end{lemma}

\begin{proof} 
Let $\tau:=\sup(\mathrm{Zero}\cap[0,1])$ be the last zero before time $1$.
Since $\P(B(1)=0)=0$, we have $\tau<1$ a.s., and $B$ has no zeros in $(\tau,1]$.
Hence on $\{B(\tau_2)=0\}$ we have $\tau_2\le \tau$ a.s., because $\tau_2\le 1$. So only the path of $B$ on $[0,\tau]$ matters.

 By the Itô excursion theorem, \cite[Chapter XII, Theorem 2.4]{revuz2004continuous}, 
 \begin{equation}\label{eq:dec-exc1}
B(t)=\sum_{n=1}^\infty 1_{(u_n,v_n)}(t) (v_n-u_n)^{\frac{1}{2}} X_n(\tfrac{t-u_n}{v_n-u_n}),\quad t\in [0,\tau],
\end{equation}
where $\{u_n\colon n\in \N\}$ and $\{v_n\colon n\in \N\}$ are random times and $X_1,X_2,\ldots$ 
are independent signed standard Brownian excursions. 
More specifically, the intervals $(u_n,v_n)$ are the jump ranges of the inverse local time or, equivalently, the 
intervals on which the local time is constant (Lemma \ref{lem:supp}). For definiteness, order the intervals by decreasing size and 
increasing position on the time axis. With this, $u_n$ and $v_n$ are 
$\mathcal G$-measurable random times for every $n$.

Note that  \(\{X_n\colon n\in \N\}\) is independent of \(\mathcal G\).
Since $\tau_1,\tau_2$ are \(\mathcal G\)-measurable, \(\{X_n\colon n\in \N\}\) is independent of $\tau_1,\tau_2$.

Multiplying \eqref{eq:dec-exc1} by $1_{[\tau_1,\tau_2]}(t)$ and renaming and renumbering, every Brownian path in the event \(\big\{B(\tau_1)=B(\tau_2)=0\big\}\) can be written as 
\begin{equation}\label{eq:dec-exc}
B(t)=\sum_{n=1}^\infty 1_{(a_n,b_n)}(t) (b_n-a_n)^{\frac{1}{2}} X_n(\tfrac{t-a_n}{b_n-a_n})
\end{equation}
for all $t\in [\tau_1,\tau_2]$, where $\{a_n\colon n\in \N\}$ and $\{b_n\colon n\in \N\}$ are \(\mathcal G\)-measurable random times and $X_1,X_2,\ldots$ 
are independent signed standard Brownian excursions.
Note that, since the zero set of $B$ has Lebesgue measure $0$ a.s., $\sum_{n=1}^\infty (b_n-a_n)=\tau_2-\tau_1$ a.s.

From \eqref{eq:dec-exc} we get
\begin{align*}
&\big(\sup_{t\in[\tau_1,\tau_2]}|B(t)|\big)^2= \sup_{t\in[\tau_1,\tau_2]}\big|B(t)\big|^2\\
&= \sup_{t\in[\tau_1,\tau_2]} \sum_{n=1}^\infty 1_{(a_n,b_n)}(t) (b_n-a_n) X_n(\tfrac{t-a_n}{b_n-a_n})^2\\
&\le \sum_{n=1}^\infty(b_n-a_n)  \sup_{t\in[0,1]}X_n(t)^2\,.
\end{align*}
The measurability of the $a_n, b_n$ w.r.t.~$\mathcal{G}$ and the independence of the $X_n$ of $\mathcal{G}$ leads to
\begin{align*}
\E\Big(  \sum_{n=1}^\infty  (b_n-a_n) \sup_{t\in[0,1]}X_n(t)^2\Big|\mathcal G\Big)
&= \sum_{n=1}^\infty  (b_n-a_n)\E\Big(   \sup_{t\in[0,1]}X_n(t)^2\Big|\mathcal G\Big)\\
&= \sum_{n=1}^\infty  (b_n-a_n)\E\Big(   \sup_{t\in[0,1]}X_1(t)^2\Big).
\end{align*}
Finally, by Proposition \ref{prop:pi-quadrat-sechstel}, we obtain 
\begin{align*}
\sum_{n=1}^\infty  (b_n-a_n)\E\Big(   \sup_{t\in[0,1]}X_1(t)^2\Big)
&= \E\Big(   \sup_{t\in[0,1]}X_1(t)^2\Big)\underset{= \tau_2-\tau_1}{\underbrace{\sum_{n=1}^\infty  (b_n-a_n)}}=\frac{\pi^2}{6} (\tau_2-\tau_1)\,.
\end{align*}
From this the claim follows using the conditional Jensen's inequality:
\begin{align*}
\E\Big(\sup_{[\tau_1,\tau_2]}\big|B(t)\big|\Big|\mathcal G\Big)&\le
\E\Big(\sup_{[\tau_1,\tau_2]}\big|B(t)\big|^2\Big|\mathcal G\Big)^{\frac 1 2}\le\frac{\pi}{\sqrt{6}} (\tau_2-\tau_1)^{\frac 1 2}.\qedhere
\end{align*}
\end{proof}%

We are ready to prove our main result:

\begin{proof}[Proof of the main theorem]  
By the strong Markov property and considering the hitting time \(\tau^{\{a\}}\) it is enough to consider 
the case $a=0$.

By Proposition \ref{prop:cover},
for every $n\in\N$ there are a $\mathcal G$-measurable random variable $J_n$ with values in $\N$ and, for $j\in\N$, $\mathcal G$-measurable random variables $\alpha_j^{(n)},\beta_j^{(n)}$ such that, almost surely,
\begin{enumerate}
\item $0\le\alpha_j^{(n)}<\beta_j^{(n)}\le1$ for $j=1,\dots,J_n$;
\item $\mathrm{Zero}\cap[0,1]\subseteq\bigcup_{j=1}^{J_n}[\alpha_j^{(n)},\beta_j^{(n)}]$;
\item $\sum_{j=1}^{J_n}\big(\beta_j^{(n)}-\alpha_j^{(n)}\big)^{1/2}<2^{-n}$.
\end{enumerate}
Moreover, for every $1\le j\le J_n$, $\alpha_j,\beta_j$ are $\mathcal{G}$-measurable random variables.
W.l.o.g.~we may assume that for all $1\le j\le J_n$ we have $\mathrm{Zero}\cap [\alpha_j,\beta_j]\ne \emptyset$.

Now for every $1\le j\le J_n$ define 

$\tau_{j,1}:=\sup\{t\in [\alpha_j,\beta_j]\colon \forall s\in [\alpha_j,\beta_j]\colon s< t\Rightarrow B(s)\ne 0\}$
and  

$\tau_{j,2}:=\inf\{t\in [\alpha_j,\beta_j]\colon \forall s\in [\alpha_j,\beta_j]\colon s> t\Rightarrow B(s)\ne 0\}$.
Then $\tau_{j,1}$ and $\tau_{j,2}$ are $\mathcal{G}$-measurable random variables with $\tau_{j,1}<\tau_{j,2}$ a.s.\ for every $1\le j\le J_n$.

Define a function $\gamma_n\colon [0,1]\to \R$ by
\[
\gamma_n(t):=\sum_{j=1}^{J_n} \frac{3}{2}\cdot  \sup\big\{|B(s)|\colon s\in [\tau_{j,1},\tau_{j,2}]\big\}\cdot 1_{[\tau_{j,1},\tau_{j,2}]}(t)\,.
\] 
We have $V_0^1(\gamma_n)\le 3 \sum_{j=1}^{J_n}\sup\{|B(s)|\colon s\in [\tau_{j,1},\tau_{j,2}]\}$.

By  Lemma \ref{th:max-exc} and the tower property of conditional expectation
\begin{align*}
\E\Big(V_0^1(\gamma_n)\Big)
&\le 3 \E\Big(\sum_{j=1}^{J_n}\sup\{|B(s)|\colon s\in [\tau_{j,1},\tau_{j,2}]\}\Big)\\
&=3 \E\Big(\E\Big(\sum_{j=1}^{J_n}\sup\{|B(s)|\colon s\in [\tau_{j,1},\tau_{j,2}]\}\big|\mathcal G\Big)\Big)\\
&=3 \E\Big(\sum_{j=1}^{J_n}\E\Big(\sup\{|B(s)|\colon s\in [\tau_{j,1},\tau_{j,2}]\}\big|\mathcal G\Big)\Big)\\
&\le3 \E\Big(\sum_{j=1}^{J_n}(\tau_{j,2}-\tau_{j,1})^{\frac{1}{2}}\frac{\pi}{\sqrt 6}\Big)
\le3\frac{\pi}{\sqrt{6}}\E\Big( \sum_{j=1}^{J_n}|\beta_j-\alpha_j|^{\frac 1 2} \Big)<\sqrt{\frac{3}{2}}\cdot \frac{\pi}{2^n}.
\end{align*}

Since $\gamma_n\ge0$ and $\gamma_n(1)=0$ almost surely, we have $0\le\gamma_n(0)\le V_0^1(\gamma_n)$. Together with the preceding estimate, this gives
\[
0\le\E(\gamma_n(0))\le\E\big(V_0^1(\gamma_n)\big)<\sqrt{\frac{3}{2}}\cdot\frac{\pi}{2^n}.
\]

Thus $\liminf_{n\to \infty} \gamma_n(0)+V_0^1(\gamma_n)=0$ a.s., such that we can find (with probability 1)
an index  $n_0$ with $|\gamma_{n_0}(0)-0|+V_0^1(\gamma_{n_0})<\delta$.
\end{proof}%

\section{Corollaries and further results}\label{sec:corollaries}

For Brownian motion on the whole nonnegative axis we get an immediate corollary to Theorem \ref{th:bm-permeable}.

\begin{corollary}\label{thm:cor-inf-horizon}
Let $\big(B(t)\big)_{t\in [0,\infty)}$ be a standard Brownian motion, \(a\in \R\) and \(\delta>0\).
Then almost surely there exists a function $\gamma\colon [0,\infty)\to \R$ with 
\begin{enumerate}
\item \(\gamma\) is a pure jump function with at most countably many jumps, and the jump locations have no accumulation point;
\item \(|\gamma(0)-a|+V_0^\infty(\gamma)<\delta\);
\item \(\{t\in [0,\infty)\colon B(t)=\gamma(t)\}=\emptyset\).  
\end{enumerate}
\begin{detail}
Set $\varepsilon_k:=\delta 2^{-(k+1)}$. Apply the main theorem on $[0,1]$ with error $\varepsilon_0$ to obtain $\gamma_0$. Recursively, given $\gamma_{k-1}$, apply the main theorem to $(B(k+t))_{t\in[0,1]}$, starting level $a_k:=\gamma_{k-1}(k)$ and error $\varepsilon_k$, to obtain $\gamma_k$; the strong Markov property justifies this step conditionally on the preceding construction. Define $\gamma(t):=\gamma_k(t)$ for $t\in[k,k+1)$. Each $\gamma_k$ avoids the Brownian graph on its interval, and $\gamma$ has finitely many jumps on every compact interval. The variation on each interval together with the jump at its left endpoint is bounded by $\varepsilon_k$, so
\[
|\gamma(0)-a|+V_0^\infty(\gamma)<\sum_{k=0}^\infty\varepsilon_k=\delta.
\]
\end{detail}
\end{corollary}

By replacing the jumps by slopes steeper than the modulus of continuity of the Brownian path, we obtain the following.

\begin{corollary}\label{thm:cor-continuous}
Let $\big(B(t)\big)_{t\in [0,\infty)}$ be a standard Brownian motion, \(a\in \R\) and \(\delta>0\).
Then almost surely there exists a function $\gamma\colon [0,\infty)\to \R$ with 
\begin{enumerate}
\item \(\gamma\) is continuous;
\item \(|\gamma(0)-a|+V_0^\infty(\gamma)<\delta\);
\item\(\{t\in [0,\infty)\colon B(t)=\gamma(t)\}\) is countable without accumulation point.  
\end{enumerate}  
\end{corollary}

\begin{theorem}
Let $M$ be a continuous local martingale.
Then the assertions of Theorem \ref{th:bm-permeable}, as well as Corollaries \ref{thm:cor-inf-horizon} and \ref{thm:cor-continuous}, also hold for $B$ replaced by \(M\).
\end{theorem}

\begin{proof}
We may assume that $M(0)=0$ a.s.~(otherwise we shift the whole situation by $M(0)$). We may assume that the filtration is
right continuous by \cite[2.44 Theorem]{HeWangYan92} (the source makes that statement for martingales, but this transfers to local martingales). 
 
By \cite[Chapter V. \S 1]{revuz2004continuous}, there is an enlargement of the probability space  
and a time change $T$  such that $B=M\circ T$ defines a Brownian motion. Since we can construct an avoiding function $\gamma$ of arbitrarily small variation for $B$, and noting that time changes do not increase the variation, $\gamma\circ T^{+}$, where \(T^{+}(t):=\inf\{s\ge 0 \colon T(s)>t\}\), will avoid $M$ with arbitrarily small variation a.s. 

For proving the assertion of Corollary \ref{thm:cor-continuous} one may have to add suitably small bumps to $\gamma$ on intervals where 
\(T^{+}\) is constant.
\begin{detail}
The flat pieces of \(T^{+}\) correspond to jumps of \(T\), hence to pairwise disjoint intervals \(I_k\) on which both \(M\) and \(\gamma\circ T^{+}\) are constant. If their common value gives an intersection, add to \(\gamma\circ T^{+}\) a continuous triangular bump supported in \(I_k\), positive in its interior and zero at its endpoints. This removes all intersections in the interior and leaves at most the two endpoints. The relevant intervals are locally finite: otherwise their \(T^{+}\)-values would yield an accumulation point of the intersection set of \(\gamma\) and \(B\). Choosing bump heights with sufficiently small summable sum preserves continuity and adds arbitrarily little total variation. Thus the intersection set remains countable without accumulation point.
\end{detail}
\end{proof}

Since the sum of a function with permeable graph and a function of bounded variation is again a function with permeable graph (\cite[Section 4]{companion_paper}), we obtain the following corollary. 
Note that its assumptions  are satisfied by continuous semimartingales in particular. 

\begin{corollary}
Let $M$ be a continuous local martingale and \(A\) a (not necessarily adapted) continuous process with finite variation and set \(X=M+A\).
Then the assertions of Theorem \ref{th:bm-permeable}, as well as Corollaries \ref{thm:cor-inf-horizon} and \ref{thm:cor-continuous}, also hold for $B$ replaced by \(X\).
\end{corollary}

\subsection*{Statement on use of large language models}

In an earlier version of this manuscript the proofs of Propositions \ref{prop:null} and \ref{prop:cover} 
were essentially the solution of Exercise 4.14 in \cite{peres2010}. We asked Claude Opus 5.5 to provide
an independent proof of Proposition \ref{prop:cover}. This proof is essentially the one given above and is considerably shorter than our original one.  

We used different LLMs for checking and correcting the draft.

\subsection*{Author's addresses}

\noindent Gunther Leobacher, Institute of Mathematics and Scientific Computing, University of Graz. 
Heinrichstraße 36, 8010 Graz, Austria.\par
{\tt gunther.leobacher@uni-graz.at}\par

\noindent Alexander Steinicke, Institute of Applied Mathematics, 
Montanuniversitaet Le\-o\-ben.
Peter-Tunner-Straße 25/I, 8700 Leoben, Austria.\par
{\tt alexander.steinicke@unileoben.ac.at}
\end{document}